\documentclass[12pt]{article}
\usepackage{graphicx} % Required for inserting images
\usepackage{latexsym}
\usepackage{tikz}
\usetikzlibrary{positioning}
\usepackage{amsfonts}
\usepackage{tkz-graph}
\usepackage{amssymb}
\usepackage{comment}
\usepackage{tikz}
\usepackage{xcolor}
\usepackage[normalem]{ulem}
\newtheorem{Theorem}{Theorem}[section]

\newtheorem{Lemma}[Theorem]{Lemma}

\newtheorem{Claim}{Claim}[section]

\newcommand{\changecolor}{black}
\newcommand{\ourgraph}{($K_3$, $P_6$)-free\ }

\begin{document}
\title{Structure of prime ($K_3$, $P_6$)-free graphs}
\author{
	Ch\'{\i}nh T. Ho\`ang
	\thanks{
		choang@wlu.ca, Department of Computer Science and Physics, Wilfrid Laurier
		University, Waterloo, Canada. Acknowledges support from NSERC of
		Canada.}
	\and
	R. Sritharan
	\thanks{
		rsritharan1@udayton.edu, Computer Science Department,
		University of Dayton, Dayton, OH 45469.} 
        }

\date{\today}

\maketitle

\begin{abstract}
	We study the chromatic number of a class of $P_6$-free graphs.  It is known that 5-coloring of $P_6$-free graphs is NP-complete, but there is a polynomial-time algorithm to find a 4-coloring of a $P_6$-free graph when it exists. A theorem of Randerath et al. [Discrete Mathematics 251 (2002) 137–153] shows that the chromatic number of a ($K_3$, $P_6$)-free graph is at most four. In this paper, we present a complete characterization of 3-chromatic and 4-chromatic ($K_3$, $P_6$)-free graphs. Using this characterization, we design fast polynomial-time algorithms to find  optimal colorings and largest weighted stable sets of ($K_3,\; P_6$)-free graphs and (paw, $P_6$)-free graphs.
\end{abstract}

\section{Introduction}
Graph coloring is a well known problem in graph theory. A {\it coloring} of a
graph $G$ is an assignment of colors to the vertices of $G$ such that no two adjacent vertices receive the
same color, and the {\it chromatic number} of $G$ (denoted by $\chi(G)$) is the minimum number of colors needed to color $G$. For a given integer $k$, $k${\it -coloring} denotes the problem of deciding whether a given graph $G$ has $\chi(G) \leq k$. The induced path on $t$ vertices is denoted by $P_t$. The clique on $t$ vertices is denoted by $K_t$. For a set ${\cal L}$ of graphs, a graph $G$ is ${\cal L}$-free if $G$ does not contain an induced subgraph isomorphic to a graph in ${\cal L}$. Recently, a lot of research has been done on $k$-coloring of $P_t$-free graphs for some given $k$ and $t$.
Ho\`ang et al. showed (\cite{Hoa2010deciding}) that $k$-coloring of $P_5$-free graph is in ${\cal P}$ for any $k \geq 1$. It is also known that 3-coloring (Randerath et al. \cite{RANDERATH2004})  and 4-coloring (Chudnovsky et al. \cite{CHUDNOVSKY20182179}) of $P_6$-free graphs are in ${\cal P}$. Huang \cite{Hua2013} proved that 5-coloring of $P_6$-free graphs and 4-coloring of $P_7$-free graphs are NP-complete. 
% BLUE
{\color{black} A graph $G$ is {\it $k$-vertex-critical} if $G$ is $k$-chromatic but every proper induced subgraph of $G$ is $(k-1)$-colorable.
Chudnovsky et al. \cite{chudnovsky2020obstruction} proved that there are 80 4-vertex-critical $P_6$-free graphs.}
% BLUE
A famous theorem of Erd\"os \cite{Erd1959} showed that there exist graphs with arbitrarily large chromatic numbers and girths. In particular, there exists $K_3$-free graphs 
%($K_t$ denotes the clique on $t$ vertices) 
with arbitrarily large chromatic numbers.  Since the structure of $P_t$-free graphs (for $t \geq 5$) is not known, research has been done on the structure and coloring of ($K_3, P_t$)-free graphs.  

Sumner \cite{sumner1981subtrees} proved that ($K_3,P_5$)-free graphs are 3-colorable. Let $N_G(v)$ denote the set of vertices of $G$ that are adjacent to vertex $v$. Two vertices $u,v$ are {\it similar} if $N_G(u) \subseteq N_G(v)$ or $N_G(v) \subseteq N_G(u)$. Randerath et al. \cite{RANDERATH2002} proved the following  theorem on the structure of $P_6$-free graphs.

\begin{Theorem}[\cite{RANDERATH2002}]\label{thm:Ran1} 
	Let $G$ be a connected ($K_3, P_6$)-free graph containing no similar vertices which is not 3-colourable.Then $G$ contains the Mycielski graph as induced subgraph and is an induced subgraph of the 16-vertex Clebsch graph.
\end{Theorem}

\begin{figure}[htbp]
	\centering
	\resizebox{0.5\linewidth}{!}{%
		\begin{tikzpicture}[
			vertex/.style={
				circle,
				draw=black,
				thick,
				minimum size=0.48cm,
				inner sep=0pt,
				font=\sffamily\scriptsize
			},
			edge/.style={
				draw=black,
				thick
			},
			yedge/.style={
				draw=blue,
				thick
			}
			]
			
			% Top vertex
			\node[vertex] (v) at (3.6, 4.5) {$v$};
			
			% Row 2: w_1 to w_5
			\foreach \i in {1,...,5} {
				\node[vertex] (w\i) at ({1.8*(\i - 1)}, 2.8) {$w_{\i}$};
				\draw[edge] (v) -- (w\i);
			}
			
			% Row 3: x_1 to x_5
			\foreach \i in {1,...,5} {
				\node[vertex] (x\i) at ({1.8*(\i - 1)}, 0.8) {$x_{\i}$};
			}
			
			% Row 4: y_1 to y_5
			\foreach \i in {1,...,5} {
				\node[vertex] (y\i) at ({1.8*(\i - 1)}, -1.2) {$y_{\i}$};
			}
			
			% Horizontal path edges along x_1 -- x_2 -- x_3 -- x_4 -- x_5
			\draw[edge] (x1) -- (x2) -- (x3) -- (x4) -- (x5);
			
			% Curved edge x1x5 curving downward between x-row and y-row
			\draw[edge] (x1) to[out=-25, in=-155, looseness=0.55] (x5);
			
			% Vertical matching edges connecting x_i to y_i
			\foreach \i in {1,...,5} {
				\draw[edge] (x\i) -- (y\i);
			}
			
			% Straight edges from w_i to x_j
			\foreach \j in {2,5} { \draw[edge] (w1) -- (x\j); }
			\foreach \j in {1,3} { \draw[edge] (w2) -- (x\j); }
			\foreach \j in {2,4} { \draw[edge] (w3) -- (x\j); }
			\foreach \j in {3,5} { \draw[edge] (w4) -- (x\j); }
			\foreach \j in {1,4} { \draw[edge] (w5) -- (x\j); }
			
			% Curved solid blue edges from w_i to y_j
			\draw[yedge] (w1) to[bend right=25] (y3);
			\draw[yedge] (w1) to[bend right=30] (y4);
			
			\draw[yedge] (w2) to[bend right=22] (y4);
			\draw[yedge] (w2) to[bend right=28] (y5);
			
			\draw[yedge] (w3) to[bend right=24] (y1);
			\draw[yedge] (w3) to[bend left=24] (y5);
			
			\draw[yedge] (w4) to[bend left=28] (y1);
			\draw[yedge] (w4) to[bend left=22] (y2);
			
			\draw[yedge] (w5) to[bend left=30] (y2);
			\draw[yedge] (w5) to[bend left=25] (y3);
			
			% Curved solid edges below the y row (y_i y_j):
			% Longer arcs (span 3): (y_5, y_2) and (y_4, y_1)
			\draw[edge] (y5) to[out=-140, in=-40, looseness=0.65] (y2);
			\draw[edge] (y4) to[out=-140, in=-40, looseness=0.65] (y1);
			
			% Shorter arcs (span 2): y1y3, y2y4, y3y5
			\draw[edge] (y1) to[out=-45, in=-135, looseness=0.55] (y3);
			\draw[edge] (y2) to[out=-45, in=-135, looseness=0.55] (y4);
			\draw[edge] (y3) to[out=-45, in=-135, looseness=0.55] (y5);
			
		\end{tikzpicture}%
	}
	\caption{The graph $G_2$}
	\label{fig:f2}
\end{figure}
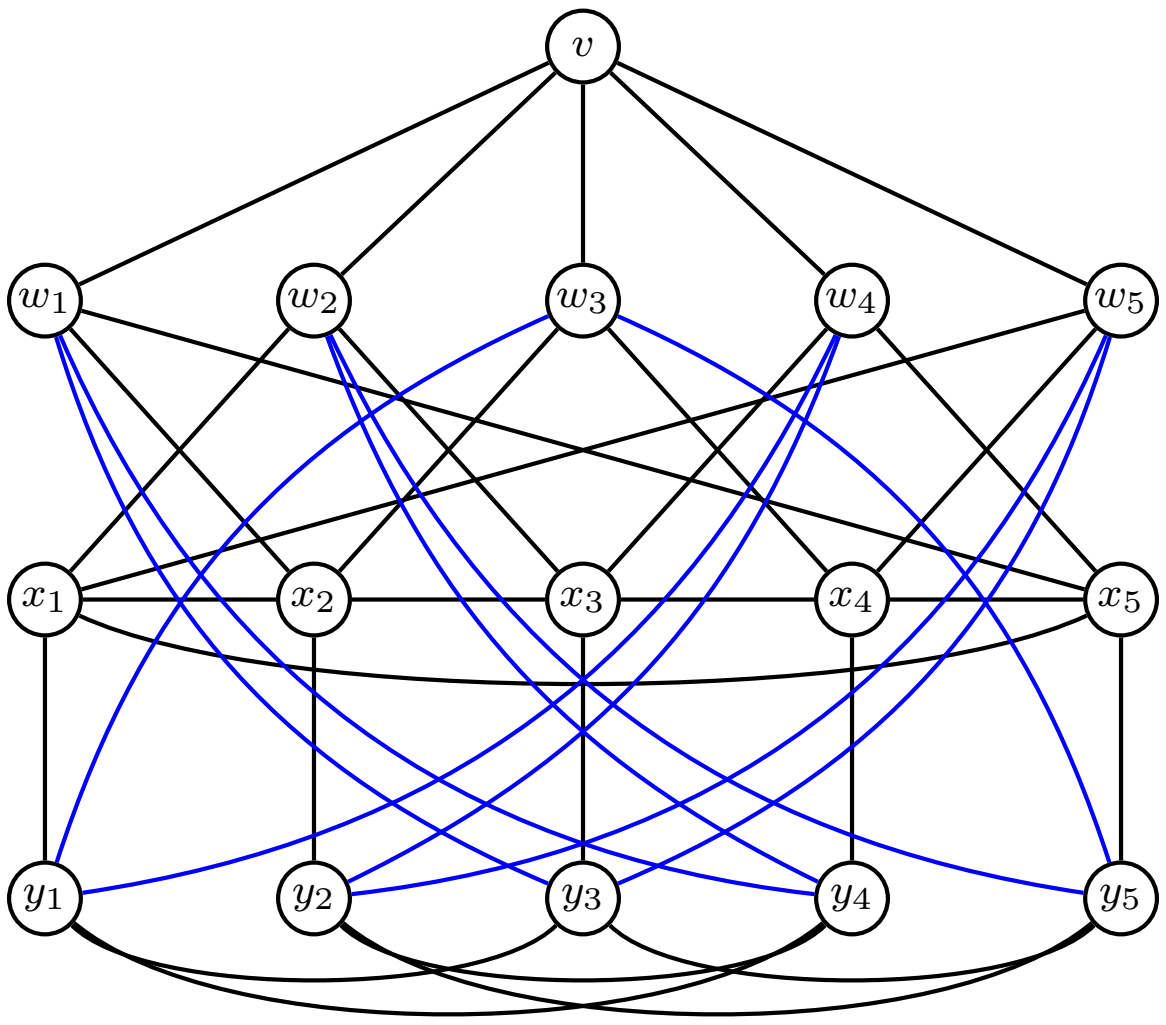

The Mycielski graph is the graph obtained by removing the five vertices $y_i$ from the graph $G_2$ in Figure \ref{fig:f2}. The Clebsch graph is the graph $G_2$ in Figure \ref{fig:f2}.

\begin{figure}[htbp]
		\centering
		\resizebox{0.5\linewidth}{!}{%
			\begin{tikzpicture}[
				vertex/.style={
					circle,
					draw=black,
					thick,
					minimum size=0.48cm,
					inner sep=0pt,
					font=\sffamily\scriptsize
				},
				edge/.style={
					draw=black,
					thick
				},
				yedge/.style={
					draw=blue,
					thick
				}
				]
				
				% Top vertex
				\node[vertex] (v) at (3.6, 4.5) {$v$};
				
				% Row 2: w_1 to w_4 (w_5 removed)
				\foreach \i in {1,...,4} {
					\node[vertex] (w\i) at ({1.8*(\i - 1)}, 2.8) {$w_{\i}$};
					\draw[edge] (v) -- (w\i);
				}
				
				% Row 3: x_1 to x_5
				\foreach \i in {1,...,5} {
					\node[vertex] (x\i) at ({1.8*(\i - 1)}, 0.8) {$x_{\i}$};
				}
				
				% Row 4: y_1 and y_4 only (y_2, y_3, y_5 removed)
				\foreach \i in {1,4} {
					\node[vertex] (y\i) at ({1.8*(\i - 1)}, -1.2) {$y_{\i}$};
				}
				
				% Horizontal path edges along x_1 -- x_2 -- x_3 -- x_4 -- x_5
				\draw[edge] (x1) -- (x2) -- (x3) -- (x4) -- (x5);
				
				% Curved edge x1x5 curving downward between x-row and y-row
				\draw[edge] (x1) to[out=-25, in=-155, looseness=0.55] (x5);
				
				% Vertical matching edges connecting x_i to y_i (only i = 1, 4 remain)
				\foreach \i in {1,4} {
					\draw[edge] (x\i) -- (y\i);
				}
				
				% Straight edges from w_1..w_4 to x_j
				\foreach \j in {2,5} { \draw[edge] (w1) -- (x\j); }
				\foreach \j in {1,3} { \draw[edge] (w2) -- (x\j); }
				\foreach \j in {2,4} { \draw[edge] (w3) -- (x\j); }
				\foreach \j in {3,5} { \draw[edge] (w4) -- (x\j); }
				
				% Remaining curved solid blue edges from w_i to y_j (only y_1 and y_4 exist)
				\draw[yedge] (w1) to[bend right=30] (y4);
				\draw[yedge] (w2) to[bend right=22] (y4);
				\draw[yedge] (w3) to[bend right=24] (y1);
				\draw[yedge] (w4) to[bend left=28] (y1);
				
				% Remaining curved solid edge below the y row: (y_4, y_1)
				\draw[edge] (y4) to[out=-140, in=-40, looseness=0.65] (y1);
				
			\end{tikzpicture}%
		}
		\caption{The graph $G_1$}
		\label{fig:f1}
	\end{figure}
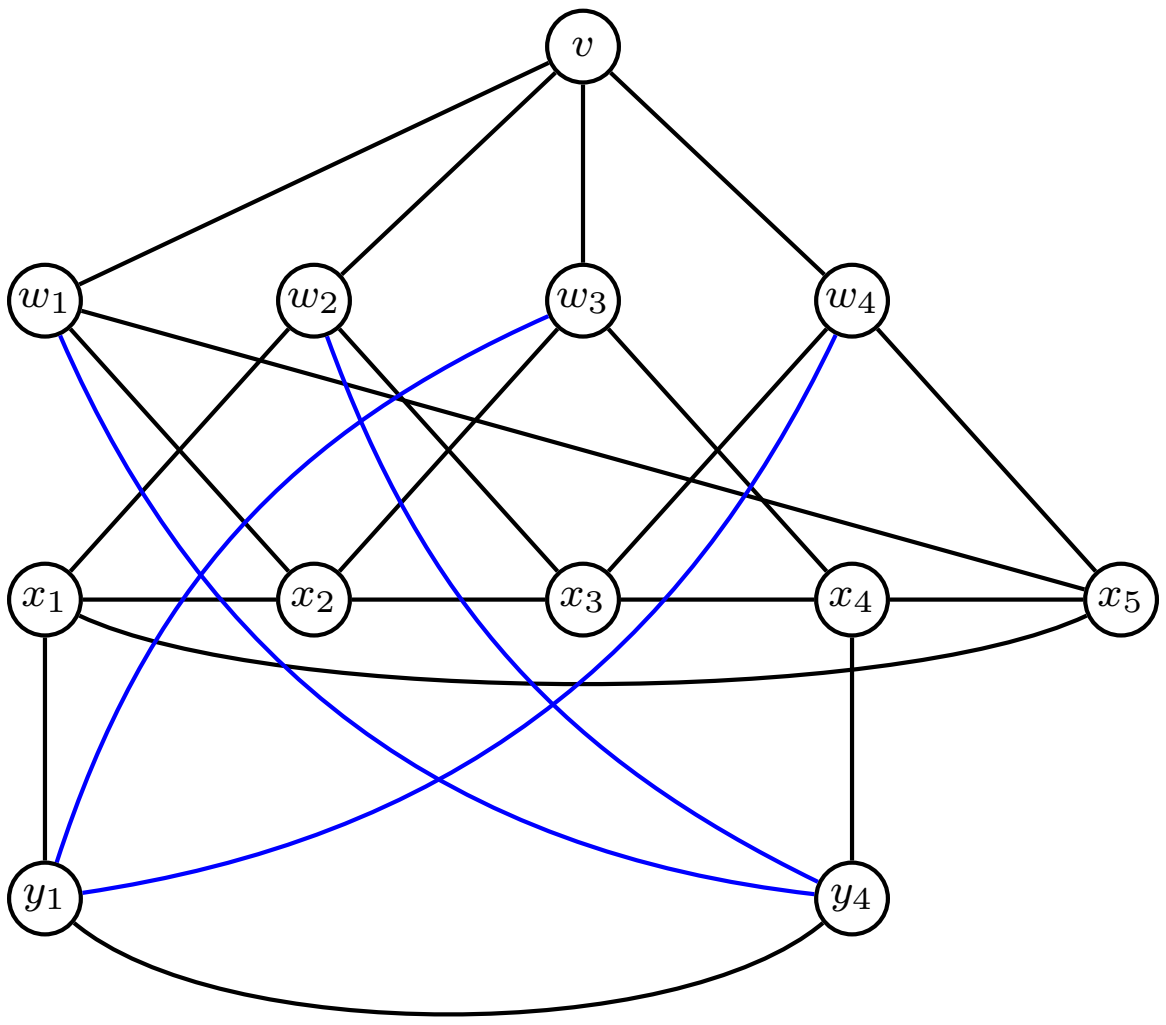

Theorem \ref{thm:Ran1} implies that ($K_3, P_6$)-free graphs are 4-colorable. Inspired by this result, we are going to establish structural results for ($K_3, P_6$)-free 3-chromatic and  4-chromatic graphs. Let $G_1 = (V_1, E_1)$ be the graph in Figure~\ref{fig:f1} and $G_2 = (V_2, E_2)$ be the graph in Figure~\ref{fig:f2}. For a set $A$ of vertices, $G[A]$ denotes the subgraph of $G$ induced by $A$.
%We note that the Mycielski graph is obtained by taking the graph $G_2$ and remove the five vertices $y_i$. 

%blue
{\color{black} Consider the graph $G_1 =(V_1, E_1)$ in Figure \ref{fig:f1}. Let $X_1 = \{ v \} \cup \{w_i \mid 1 \leq i \leq 4\} \cup \{x_i \mid 1 \leq i \leq 5\}$ and let ${\cal F}_1 = \{G_1[A] \mid X_1 \subseteq A \subseteq V_1 \}$.

Consider the graph $G_2 = (V_2, E_2)$ in Figure \ref{fig:f2} . Let $X_2 = \{ v \} \cup \{w_i \mid 1 \leq i \leq 5 \} \cup \{x_i \mid 1 \leq i \leq 5\}$ and
${\cal F}_2 = \{G_2[A] \mid X_2 \subseteq A \subseteq V_2 \}$. 
} %blue

Let $G, H$ be two vertex disjoint graphs. Let $x \in V(G)$ and $E_x$ denote the set of edges of $G$ incident to $x$.
Informally, by substituting $H$ for a vertex $x \in G$, we obtain a graph taken from $G$ by removing $x$ and adding $H$ and all edges $uv$ for all $v \in V(H)$ and $u$ satisfying $u\in V(G)-x $ and $ux \in E_x$.
Formally, by substituting $H$ for $x$, we obtain a graph $G'$ with vertices $V(G') = (V(G) \setminus \{x\}) \cup V(H) $ and edges $E(G') = E(H) \cup (E(G) \setminus E_x) \cup \{uv | u \in V(G) \setminus \{x\} , v \in V(H)$, and $ux \in E(G)\}$. 
Let $G$ be a graph and $x$ be a vertex in $G$, then $M_G(x)$ denotes the set of non-neighbors of $x$ in $G$; recall that $N_G(x)$ denotes the set of neighbors of $x$ in $G$. When the context is clear, we will write $N(x) = N_G(x)$ and $M(x) = M_G(x)$.  
%If $X \subseteq V(G)$, then $G[X]$ denotes the subgraph of $G$ induced by $X$.  
Let $C_k$ denote the chordless cycle on $k$ vertices.

The main purpose of this paper is to improve Theorem~\ref{thm:Ran1} by characterizing 3-chromatic and 4-chromatic ($K_3, P_6$)-free graphs, as follows:

\begin{Theorem}\label{thm:char-3-chromatic}
    Let $G$ be a connected ($K_3$, $P_6$)-free graph. Then $G$ is 3-chromatic if and only if (i) $G$ contains a $C_5$ and a vertex $x$ such that $G[M(x)]$ is bipartite, or (ii) $G$ is obtained from a graph in ${\cal F}_1$ by substituting stable sets for vertices.
\end{Theorem}

\begin{Theorem}\label{thm:4-chromatic}
	Let $G$ be a connected $\{K_3, P_6\}$-free graph. Then $G$ is 4-chromatic if and only if $G$ can be constructed from a graph in ${\cal F}_2$ by substituting stable sets for vertices.  
\end{Theorem}

As a corollary of Theorems \ref{thm:char-3-chromatic} and \ref{thm:4-chromatic}, we obtain (i) a simple polynomial-time algorithm to find a largest stable set in a $\{K_3, P_6\}$-free graph and (ii) a fast algorithm to optimally color a \ourgraph graphs. In Section \ref{sec:structure}, we establish preliminary results on the structure of \ourgraph graphs. 
In Section \ref{sec:characterization}, we prove Theorems \ref{thm:char-3-chromatic} and \ref{thm:4-chromatic}. In Section \ref{sec:optimizing}, we give algorithms for finding optimal coloring and finding a largest weighted stable set of  \ourgraph graphs.

\section{Structure of ($K_3,P_6$)-free graphs }\label{sec:structure}

Let $G$ be a graph. If $uv \in E(G)$ for some two vertices $u,v$ of $G$, then we say that $u$ {\it sees} $v$; otherwise, we say that $u$ {\it misses} $v$.
A set $M \subseteq V(G)$ is a {\it module} if every vertex in $V(G) \setminus M$ is adjacent to all vertices of $M$, or to no vertices of $M$. A module $M$ is {\it trivial} if $M = \emptyset, |M| =1$, or $M = V(G)$. 
%Thus, non-trivial modules are homogeneous sets.  
%
%
{\color{\changecolor}
Two vertices $u,v$ are {\it twins} if $N(u)\setminus \{v\} = N(v) \setminus \{u\}$. Twins are similar vertices but the converse is not necessarily true. Twins form a non-trivial module in a graph with at least three vertices.  
}
A graph is {\it prime} if contains no non-trival modules. 
Note that prime graphs with at least three vertices are connected. To prove Theorems \ref{thm:char-3-chromatic} and \ref{thm:4-chromatic}, we will need to understand the structure of prime ($K_3,P_6$)-free graphs.

We write $C_k \, v_1 v_2 \ldots v_k$ to denote the chordless cycle with vertices $v_1, v_2, \ldots , v_k$, edges $v_i v_{i+1}$ with the subscripts taken modulo $k$.
\begin{Lemma}\label{lem:C6-twin}
Let $G$ be a prime $\{K_3, P_6\}$-free graph with a $C_6 \; v_1 v_2 \cdots v_6$, then there is no vertex $x$ with $N(x) \cap C_6 =\{v_i, v_{i+2} \}$ for some $i$.
\end{Lemma}
{\bf Proof of Lemma~\ref{lem:C6-twin}.} Without loss of generality, suppose vertex $x$ existed
such that $N(x) \cap C_6 = \{v_3, v_5\}$. 
{\color{\changecolor}
As $G$ is prime, $v_4$ and $x$ cannot be twins in $G$; 
}
thus,
we can assume there exists vertex $y$ such that $y$ sees $x$ and $y$ misses $v_4$ 
{\color{\changecolor} (the case $y$ misses $x$ and sees $v_4$ is symmetric). 
}
As $G$ has no $K_3$, $y$ misses each of $v_3$, $v_5$.
Now, $y$ misses $v_1$; otherwise, as $G$ has no $K_3$, 
$v_4 v_5 x y v_1 v_2$ is a $P_6$. Also, $y$ misses $v_2$; otherwise, $v_4 v_5 x y v_2 v_1$ is a $P_6$.
By symmetry, $y$ misses $v_6$. Now, $y x v_3 v_2 v_1 v_6$ is a $P_6$.
$\Box$ % lem:C6-twin

In the theorem below, $d(v)$ denotes the degree of a vertex $v$, and $\Delta = \Delta(G)$ denotes the maximum degree of $G$. 
\begin{Theorem}\label{thm:structure}
Let $G$ be a prime $\{K_3, P_6\}$-free graph with $\Delta \geq 4$ such that $G[M(v)]$ is not bipartite for some vertex $v$ with $d(v) = \Delta$. Then (i) for $\Delta = 4$, we have $G \in {\cal F}_1$, and (ii) for $\Delta \geq 5$, we have $G \in {\cal F}_2$.
\end{Theorem}
To prove Theorem \ref{thm:structure}, we will need the following preliminary result. 
\begin{Claim} \label{clm:nv-sees-two-in-C}
Let $G$ be a connected $\{K_3, P_6\}$-free graph with a vertex $v$ such that $G[M(v)]$ contains an induced cycle $C_5$. Then every vertex $w \in N(v)$ sees exactly two non-adjacent vertices of the $C_5$.
\end{Claim}
%{\bf Proof of Claim~\ref{clm:nv-sees-two-in-C}.} 
%\marginpar{\bf Very much their proof! prime/similar not used. Just cite instead?}
\noindent
{\bf Proof of Claim \ref{clm:nv-sees-two-in-C}}.
Let $C = C_5$ $ x_1 x_2 \cdots x_5$ and $w$ be a vertex in $N(v)$. As $G$ has no $K_3$, $w$ sees
at most two vertices on $C$.
If $w$ sees exactly one vertex, say $x_1$, on $C$, then
$v w x_1 x_2 x_3 x_4$ is a $P_6$. Suppose $w$ misses every vertex
on $C$. 
Let $P = w z_1 \cdots z_k x_i$ be a shortest path from $w$ to a vertex $x_i \in C$. We may assume $i=1$. 
As $G$ has no $K_3$, either $z_k x_1 x_2 x_3$ is an induced path or $z_k x_1 x_5 x_4$ is an induced path; we will assume it is $z_k x_1 x_2 x_3$.
Note that $z_1 \not\in N(v)$ because $G$ is $K_3$-free.
Now, if $v$ is on $P$, then $w (v=z_1) \cdots z_k x_1 x_2 x_3$ is an induced
path on at least 6 vertices. Otherwise, the set $\{v, w, z_1, \cdots , z_k, x_1, x_2, x_3\}$
contains a $P_6$. 
Therefore, as $G$ has no $K_3$,
it follows that $w$ sees exactly two non-adjacent vertices of $C$.
$\Box$ % clm:nv-sees-two-in-C

Our proof of Theorem \ref{thm:structure} mirrors the structure of the argument for Theorem 6 in \cite{RANDERATH2002}, 
with adjustments for twins.

\noindent
{\bf Proof of Theorem~\ref{thm:structure}.}
%As $G$ is a prime graph, $G$ is connected.

As $G$ is $\{K_3, P_6\}$-free and $G[M(v)]$ is not bipartite, we
can assume $G[M(v)]$ contains the chordless cycle  $C = C_5$ $ x_1 x_2 \cdots x_5$.
First, we prove some claims that are needed later.
%
\begin{comment}

\begin{Claim} \label{clm:nv-sees-two-in-C}
Every $w \in N(v)$ sees exactly two non-adjacent vertices of $C$.
\end{Claim}
%{\bf Proof of Claim~\ref{clm:nv-sees-two-in-C}.} 
%\marginpar{\bf Very much their proof! prime/similar not used. Just cite instead?}
\noindent
{\bf Proof of Claim \ref{clm:nv-sees-two-in-C}}.
Let $C = C_5$ $ x_1 x_2 \cdots x_5$ and $w$ be a vertex in $N(v)$. As $G$ has no $K_3$, $w$ sees
at most two vertices on $C$.
If $w$ sees exactly one vertex, say $x_1$, on $C$, then
$v w x_1 x_2 x_3 x_4$ is a $P_6$. Suppose $w$ misses every vertex
on $C$. 
%
Let $P = w z_1 \cdots z_k x_i$ be a shortest path from $w$ to a vertex $x_i \in C$. We may assume $i=1$. 
As $G$ has no $K_3$, either $z_k x_1 x_2 x_3$ is an induced path or $z_k x_1 x_5 x_4$ is an induced path; we will assume it is $z_k x_1 x_2 x_3$.
Note that $z_1 \not\in N(v)$ because $G$ is $K_3$-free.
Now, if $v$ is on $P$, then $w (v=z_1) \cdots z_k x_1 x_2 x_3$ is an induced
path on at least 6 vertices. Otherwise, $v w z_1 \cdots z_k x_1 x_2 x_3$
is an induced path on at least 6 vertices. 
Therefore, as $G$ has no $K_3$,
it follows that $w$ sees exactly two non-adjacent vertices of $C$.
$\Box$ % clm:nv-sees-two-in-C
\end{comment}
\begin{Claim} \label{clm:C-sees-Nv}
Every vertex in $C$ sees at least a vertex in $N(v)$.
\end{Claim}
{\bf Proof of Claim~\ref{clm:C-sees-Nv}.} 
Suppose $x_1$ misses every vertex in $N(v)$. As $v$ has maximum
degree and every $x_i$ sees two vertices of $C$, every $x_i$ misses
at least two vertices in $N(v)$.

Let $w_1 \in N(v)$ and $w_2 \in N(v)$ be vertices that $x_5$ misses;
by Claim~\ref{clm:nv-sees-two-in-C}, each of $w_1$, $w_2$ sees $x_2$ and $x_4$.
Let $w_3 \in N(v)$ be a vertex that $x_2$ misses; by Claim~\ref{clm:nv-sees-two-in-C}, $w_3$ sees $x_3$ and $x_5$. Now, the
$C_6$ $v w_3 x_5 x_1 x_2 w_2$ with vertex $w_1$ is in violation of Lemma~\ref{lem:C6-twin}.
$\Box$ % clm:C-sees-Nv

\begin{Claim} \label{clm:pair-in-C-sees-one-in-Nv}
Ever pair of non-adjacent vertices of $C$ has at most one common
neighbor in $N(v)$.
\end{Claim}
{\bf Proof of Claim~\ref{clm:pair-in-C-sees-one-in-Nv}.}
By way of contradiction, without loss of generality, for $\{w_1, w_2\} \subseteq N(v)$, suppose each of $x_2$, $x_4$ sees each of $w_1$, $w_2$.
By Claim~\ref{clm:C-sees-Nv}, we may assume $x_3$ sees $w_3 \in N(v)$ since $G$ has no $K_3$. Then, by
Claim~\ref{clm:nv-sees-two-in-C}, $w_3$ sees one of $x_1$, $x_5$; given the symmetry,
we assume $w_3$ sees $x_5$. Then, the $C_6$ $v w_3 x_5 x_1 x_2 w_2$
with vertex $w_1$ is in violation of Lemma~\ref{lem:C6-twin}.
$\Box$ % clm:pair-in-C-sees-one-in-Nv
%\marginpar{I see only one case}

\begin{Claim} \label{clm:conn}
$G[M(v)]$ is connected.
\end{Claim}
{\bf Proof of Claim~\ref{clm:conn}.}
Suppose $G[M(v)]$ is disconnected and consider a component $C'$ of $G[M(v)]$ different from the component containing $C$. Let $w_1 \in N(v)$ be a vertex that  sees a vertex $u \in C'$. 
%
%If $N(u) \subseteq N(v)$, then in order that $u$, $v$ not be a twin, $u$ misses some vertex
%in $N(v)$. On the other hand, if $u$ sees a vertex that $v$ misses, then
%as $v$ has maximum degree, $u$ misses some vertex in $N(v)$; 
%
{\color{black} 
If $u$ sees every vertex in $N(v)$, then since $v$ has maximum degree, $u$ and $v$ are twins, 
a contradiction to the assumption that $G$ is prime. So, we may assumme $u$ misses $w_2$.
}
%Let $u$ miss $w_2 \in N(v)$. \marginpar{old proof misses a case}
%
%Then, $u w_1 v w_2 x_i x_{i+1}$, where
%$x_i$ is a vertex on $C$ that $w_2$ sees (by Claim~\ref{clm:nv-sees-two-in-C},
%$x_i$ exists), is a $P_6$.
% need to show w1 misses x_i x_{i+1} (in this direction)
%
{\color{\changecolor}
By Claim \ref{clm:nv-sees-two-in-C}, we may assume $w_2$ sees $x_i, x_{i+2}$. By Claim \ref{clm:pair-in-C-sees-one-in-Nv}, $w_1$ misses $x_i$ or $x_{i+2}$. We may assume $w_1$ misses $x_i$. Vertex $w_1$ must see $x_{i+1}$ for otherwise $u w_1 v w_2 x_i x_{i+1}$ is a $P_6$. Similarly, $w_1$ must see $x_{i-1}$. But now $u w_1 v w_2 x_{i+2} x_{i+3}$ is a $P_6$.
} %change color
$\Box$ % clm:conn

We continue with the proof of Theorem~\ref{thm:structure}.

Suppose $d(v) = 4$ with $N(v) = \{w_1, w_2, w_3, w_4\}$. Given the previous claims, we can assume $w_i$ sees $x_{i-1}$ and $x_{i+1}$,
$1 \leq i \leq 4$. If $G$ had no additional vertices, then
$G \in {\cal F}_1$.

Suppose $G$ had additional vertices; only vertices $w_1$, $w_2$,
$w_3$, $w_4$, $x_1$, or $x_4$ could have an additional neighbor in $G$.

Suppose $G$ had an additional vertex that sees a vertex on $C$;
let $y_4$ be a vertex such that $y_4$ sees $x_4$. Then, $y_4$ misses
$x_1$; otherwise, the $C_6$ $y_4 x_4 w_3 v w_2 x_1$ with vertex $x_5$ is
in violation of Lemma~\ref{lem:C6-twin}. Now, $y_4$ must see $w_1$; otherwise, $y_4 x_4 x_3 x_2 w_1 v $ is a $P_6$. Also, $y_4$ sees $w_2$;
otherwise, the $C_6$ $y_4 x_4 x_3 w_2 v w_1 $ with vertex $x_5$ is in violation of Lemma~\ref{lem:C6-twin}. As $G$ has no $K_3$, $y_4$ misses
$w_3$. Finally, $y_4$ misses $w_4$; otherwise, $w_4 y_4 x_4 w_3 x_2 x_1$
is a $P_6$.

If $d(y_4)$ = 3, then there cannot be an additional vertex $y_1$ that
sees $x_1$; otherwise, as $y_4$ misses $y_1$,
$y_1 x_1 x_2 x_3 x_4 y_4$ is a $P_6$.
Now, suppose $d(y_4)$ = 4 and  $y_4$ sees additional vertex $y_1$. Then,
$y_1$ sees $x_1$; otherwise, $y_1 y_4 x_4 x_3 x_2 x_1$ is a $P_6$.
Now, $y_1$ sees $w_4$; otherwise, $y_1 y_4 x_4 x_5 w_4 v$ is a $P_6$.
As $G$ has no $K_3$, $y_1$ misses $w_1$ and $w_2$. Finally, $y_1$ sees
$w_3$; otherwise, the $C_6$ $y_1 w_4 v w_3 x_2 x_1$ with vertex $w_1$
is in violation of Lemma~\ref{lem:C6-twin}. Now, the adjacencies of vertices {\color{\changecolor} $w_1, w_2, w_3, w_4, x_1,x_4, y_1$ and $y_4$ }  are completely determined. {\color{\changecolor} We see that $G$ is isomorphic to $G_1$.} The case of
an additional vertex seeing vertex $x_1$ 
of $C$ is symmetric. We can now conclude that if $G$ had an additional vertex that sees a vertex on $C$, then $G \in {\cal F}_1$.

Now let $t$ be an additional vertex that misses every vertex on $C$.
Suppose $t$ sees $w_4$. Then, $t$ sees $w_3$; otherwise, $t w_4 v w_3 x_2 x_1$ is a $P_6$.
Then, $t$ sees $w_2$; otherwise, $t w_3 v w_2 x_1 x_5$ is a $P_6$.
Then, $t$ sees $w_1$; otherwise, $t w_2 x_3 x_4 x_5 w_1$ is a $P_6$. 
%\marginpar{this is simpler}
%
%\sout{Now, the $C_6$ $t w_2 x_3 x_4 x_5 w_1$ with vertex $v$ is in violation
%of Lemma~\ref{lem:C6-twin}.} 
%
{\color{\changecolor} Now we have $d(t) = d(v) = 4$. So $v$, $t$ are twins, a contradiction to the assumption that $G$ is prime. 
}
Thus, we can now assume $t$ misses $w_4$.
Then, $t$ misses $w_3$; otherwise, $t w_3 v w_4 x_5 x_1$ is a $P_6$.
Then, $t$ misses $w_2$; otherwise, $t w_2 v w_3 x_4 x_5$ is a $P_6$.
Then, $t$ misses $w_1$; otherwise, $t w_1 v w_2 x_3 x_4$ is a $P_6$.
Therefore, there is no such vertex $t$,  and in every case, $G \in {\cal F}_1$.

Now, suppose $d(v) \geq 5$; then, it follows from Claim~\ref{clm:nv-sees-two-in-C}
and 
Claim~\ref{clm:pair-in-C-sees-one-in-Nv} 
that $d(v)$ = 5; let
$N(v) = \{w_1, w_2, w_3, w_4, w_5\}$. Given the previous claims, we can assume $w_i$ sees $x_{i-1}$ and $x_{i+1}$,
$1 \leq i \leq 5$. If $G$ had no additional vertices, then
$G \in {\cal F}_2$.

Each vertex $x_i$ on $C$ can have at most one additional neighbor in $G$.
Let $y_1$ be an additional vertex that sees a vertex on $C$; as $G$
has no $K_3$, $y_1$ sees at most two vertices on $C$, and when it
sees two vertices on $C$ those vertices must be non-adjacent.

{\color{\changecolor}Suppose $y_1$ has two neighbors in $C$. 
}
Without loss of generality, we may assume $y_1$ sees $x_1$ and $x_4$. Then,
the $C_6$ $y_1 x_4 w_3 v w_2 x_1$ with vertex $x_5$ is
in violation of Lemma~\ref{lem:C6-twin}. Now, suppose $y_1$ is
adjacent to only $x_1$ on $C$. 
As $G$ has no $K_3$, $y_1$ misses
$w_2$ and $w_5$. 
Now, $y_1$ sees $w_3$; otherwise, $y_1 x_1 w_2 v w_3 x_4$
is a $P_6$. Also, $y_1$ sees $w_4$; otherwise, $x_1 y_1 w_3 v w_4 x_3$
is a $P_6$. Finally, $y_1$ misses $w_1$; otherwise, 
$w_1 y_1 w_3 x_4 x_3 w_2$ is $P_6$. Symmetry can be used to
deduce similar adjacencies for any additional vertex $y_i$ that sees only
$x_i$ on $C$.

If additional vertex $y_2$ seeing only $x_2$ on $C$ existed with $y_1$,
then $y_1$ misses $y_2$; otherwise, $y_2 y_1 x_1 w_2 v w_1$ is a $P_6$.
Also, if additional vertex $y_3$ seeing only $x_3$ on $C$ existed
with $y_1$, then $y_1$ sees $y_3$; otherwise, 
$y_3 w_1 v w_3 y_1 x_1$ is a $P_6$.

Now, let $t$ be an additional vertex that misses every vertex on $C$.
Arguments similar to the ones employed in the case when $d(v)$ = 4 can
be used to show that $t$ misses every vertex $w_i$. Finally, as
$G$ has no $P_6$, $t$ has to miss any vertex $y_i$ that existed. This implies $G$ is not connected, a contradiction. 
Therefore, there is no such vertex $t$,  and in every case, $G \in {\cal F}_2$.
$\Box$ % end of proof of structure theorem

%\begin{Theorem}\label{thm:4-chromatic}
%  Let $G$ be a connected $\{K_3, P_6\}$-free graph. Then $G$ is 4-chromatic if and only if $G$ can be constructed from a graph in ${\cal F}_2$ by substituting stable sets for vertices.  
%\end{Theorem}
%{\bf Remark}. The theorems hold with $K_3$ replaced by paw. 

\section{Characterization of $k$-chromatic (paw, $P_6$)-free graphs }\label{sec:characterization}
A module $M$ is {\it strong} if it does not overlap another module. Module $M$ is {\it maximal}  if $M \not= V(G)$ and there is no module $M' \not= V(G)$ with $M \subset M'$. Gallai \cite{Gal1967} showed that if both $G$ and its complement $\overline{G}$ are connected then all maximal modules are strong (see \cite{MafPre2001} for an English translation of Gallai's paper). In this case, the maximal modules of $G$ form a partition of $V(G)$. 
%The {\it join} of two graphs $A,B$ is the graph obtained by taking $A$, $B$ and joining each vertex of $A$ to each vertex of $B$ by an edge (so $A$ is complete to $B$ and vice versa). 

%Let $G$ be a connected graph. Suppose $G$ is a not a join of two graphs, then $V(G)$ can be uniquely partitioned into maximal modules (see \cite{?}). 
%\marginpar{if $G$ is not connected, then two maximal modules may overlap} 

Let $G$ be a graph such that both $G$ and $\overline{G}$ are connected. The \emph{skeleton} of $G$, denoted $G_{s}$, is the graph obtained by contracting each maximal module to a single vertex (and removing any loops and multiple edges created). Note that $G_{s}$ is a prime induced subgraph of $G$, induced by a set containing exactly one vertex $r_M$ from each maximal module $M$ in $G$. We may think of $r_M$ as a representative of $M$ in the skeleton $G_s$.
%A \emph{blowup} of a graph $G$ is a graph obtained by substituting non-empty cliques for some vertices of $G$.
 Let $M_1$, $M_2$,\dots, $M_m$ be a partition of $V(G)$ into maximal modules. Note that $M_p \cap M_q$ = $\emptyset$ for all $p\neq q$, $p$ and $q \in [m]$. {\it If $G$ is $K_3$-free then each $M_i$ is a stable set, and thus $\chi(G) = \chi(G_s)$}. We note that $G$ can be obtained from $G_s$ by substituting stable sets $M_i$ for vertices $r_{M_i}$. 
 %Two vertices $u,v$ are {\it twins} if $N(u)\setminus \{v\} = N(v) \setminus \{u\}$. Twin are similar vertices but the converse is not necessarily true. 
 Any two vertices in a module $M_i$ of a connected $K_3$-free graph are twins. We will use this fact in establishing the results in this section.

%Let $\chi(G) = k$ and let $\chi(G[S_p]) = k_p$, for all $p\in [m]$. We define \emph{clique skeleton} of $G$ as the graph obtained from $G$ by recursively substituting a clique $Q_p$ of size $k_p$ for each maximal module $S_p$ in $G$, where $p \in [m]$. We use $G(Q_1, Q_2,\dots,Q_m)$ to denote the clique skeleton of $G$. Note that the clique skeleton of a graph $G$, say $H$, is a blowup of the skeleton of $G$ and $\chi(G)$ = $\chi(H)$. \\

We will actually establish stronger theorems that involves the  {\it paw} which is the graph with vertices $a,b,c,d$ and edges $ab, bc, bd, cd$. Olariu \cite{olariu1988paw} proved the following: 
\begin{Theorem}[\cite{olariu1988paw}]\label{thm:paw}
    A connected paw-free graph is either $K_3$-free or a complete multipartite graph.
\end{Theorem}
A vertex $x$ of a graph $G$ is {\it bipartite-residual} if $G[M(x)]$ is bipartite.
%The  graph $G$ is {\it nearly bipartite} if every vertex of $G$ is bipartite-residual.

\begin{Lemma}\label{lem:degree3}
    Let $G$ be a connected (paw, $P_6$)-free graph. If $\Delta(G) \leq 3$, then $G$ is complete multipartite or contains a bipartite-residual vertex.
\end{Lemma}
\noindent
{\it Proof Lemma \ref{lem:degree3}.} Let $G$ be a graph satisfying the hypothesis of the lemma. If $G$ contains a $K_3$, then by Theorem \ref{thm:paw}, $G$ is complete multipartite and the lemma holds trivially. So $G$ is $K_3$-free.  The lemma clearly holds if $\Delta(G) \leq 2$, so we may assume $\Delta(G) = 3$. Suppose there is a vertex $v$ with $d(v) = \Delta(G)$ such that $G[M(v)]$ contains an odd cycle.  Since $G$ is ($K_3$, $P_6$)-free, the odd cycle is a $C_5$ with vertices $x_1, \ldots , x_5$ and edges $x_i x_{i+1}$ for $i = 1, \ldots , 5$ with the subscripts taken modulo 5.  

Let $w_1, w_2, w_3$ be the three neighbours of $v$. By Claim \ref{clm:nv-sees-two-in-C}, there are six edges each of which has an endpoint in $\{w_1, w_2, w_3\}$ and the other endpoint in the $C_5$. It follows that some vertex in the $C_5$ has degree 4, a contradiction. \hfill $\Box$

We say that $G$ is {\it co-connected} if its complement is connected.

\noindent 
{\it Proof of Theorem \ref{thm:char-3-chromatic}}. The ``if'' part is obvious. We only need to prove the ``only if'' part. Let $G$ be a connected 3-chromatic ($K_3$, $P_6$)-free graph. If $G$ is not co-connected, then $V(G)$ can be partitioned into two sets $A,B$ such that there are all edges between $A$ and $B$. Since $G$ is $K_3$-free, $A$ and $B$ must be stable sets, and thus $G$ is 2-colorable, a contradiction. So $G$ is co-connected. Let $G_s$ be a (prime) skeleton of $G$. As discussed above,  we know that $\chi(G_s) = \chi(G)$. Consider a module $M_i$ and its representative vertex $r_{M_i} \in G_s$. It is easy to see that if $r_{M_i}$ is bipartite-residual in $G_s$, then any vertex $x \in M_i$  is bipartite-residual in $G$. Now, $G_s$ must contain a $C_5$, for otherwise $G_s$ is bipartite and 2-colorable, a contradiction. If $\Delta(G_s) \leq 3$ then we are done by Lemma \ref{lem:degree3}. We may assume $\Delta(G_s) \geq 4$. Let $x$ be a vertex of degree $\Delta(G_s)$. We are done if $G_s[M(x)]$ is bipartite, as discussed above.  So we may assume $G_s[M(x)]$ is not bipartite.    By Theorem \ref{thm:structure}, if $\Delta(G_s) \geq 5$, then $\chi(G_s) \geq 4$, a contradiction. So, we have $\Delta(G_s)$ = 4. Theorem \ref{thm:structure} implies that $G_s \in {\cal F}_1$. Thus $G$ is obtained from $G_s \in {\cal F}_1$ by substituting stable sets for vertices. \hfill $\Box$

\noindent{\it Proof of Theorem \ref{thm:4-chromatic}}. The proof is similar to that of Theorem \ref{thm:char-3-chromatic} and we use essentially the same notation. Let $G$ be a connected 4-chromatic ($K_3$, $P_6$)-free graph. Then $G$ contains no bipartite-residual vertex; also, $G$ is co-connected and $G_s$  contains a $C_5$. If $\Delta(G_s) \leq 3$, then  by Lemma \ref{lem:degree3}, we have $\chi(G_s) = \chi(G) \leq 3$, a contradiction.  If $\Delta(G_s) = 4$, then  by Theorem \ref{thm:structure}, we have $\chi(G_s) = \chi(G) \leq 3$, a contradiction. So we have $\Delta(G_s) \geq 5$. Theorem \ref{thm:structure} implies that $G_s \in {\cal F}_2$. Thus $G$ is obtained from $G_s \in {\cal F}_2$ by substituting stable sets for vertices. \hfill $\Box$

\begin{Theorem}\label{thm:complete}
    Let $G$ be a connected (paw, $P_6$)-free graph. Then one of the following statement holds.
    \begin{description}
        \item[(i)] $G$ is complete multipartite.
        \item[(ii)] $G$ contains a bipartite-residual vertex, and therefore $G$ is 3-colorable. 
        \item[(iii)] $G$ can be obtained from a graph in $ {\cal F}_1 \cup {\cal F}_2$ by substituting stable sets for vertices, and therefore $G$ is 4-colorable.
    \end{description}
\end{Theorem}
\noindent
{\it Proof of Theorem \ref{thm:complete}.} Let $G$ be a connected (paw, $P_6$)-free graph. By Theorem \ref{thm:paw}, if $G$ contains a $K_3$, then $G$ is complete multipartite. So we may assume $G$ is $K_3$-free. Now, the theorem follows from Theorems \ref{thm:char-3-chromatic} and \ref{thm:4-chromatic}. \hfill $\Box$

\section{Optimizing ($K_3$, $P_6$)-free graphs}\label{sec:optimizing}
\subsection{Fiding an optimal coloring}\label{sec:coloring}

%\marginpar{we need to state the complexities of known coloring algorithms}
In this section, we show there is an $O(n(n+m))$ algorithm to find an optimal coloring of a ($K_3$, $P_6$)-free graph. We note a time complexity for the coloring algorithm   in \cite{RANDERATH2002} was not provided. 
%in $O(n^2 (n+m))$ time. 
As usual, $n$ and, respectively, $m$  denote the number of vertices and, respectively, edges of the input graph.  Let $G$ be a ($K_3$, $P_6$)-free graph. For the purpose of coloring, we may assume without loss of generality that $G$ is connected and co-connected. We only need to color the skeleton $G_s$ of $G$. It is well known (see \cite{mcconnell1994linear}) that the skeleton of a graph can be computed in linear time. We will check if $G$ is (i) 2-colorable, or (ii) 3-colorable, or (iii) 4-colorable. Checking (i) amounts to checking if $G$ is bipartite (2-colorable); if not, then we can find an odd cycle that necessarily must be a $C_5$. To check (ii), for each vertex $x$ of $G_s$, check in $O(n+m)$ time if $G_s[M(x)]$ is bipartite, if so we can 3-color $G_s$ in linear time. We may need to look at all vertices, so this step takes $O(n(n+m))$ time. If this step fails, then we check if $G_s$ is isomorphic to any of the graphs in ${\cal F}_1$. Since these graphs are finite, this step takes constant time. If this step succeeds, we can color $G_s$ (and thus $G$) with 3 colors. If not, we know $G_s$ is 4-chromatic. Relying on Theorem \ref{thm:4-chromatic}, we know $G_s$ is isomorphic to one of the finite graphs in ${\cal F}_2$ and thus we can 4-color $G_s$ and $G$. 

\subsection{Finding a largest weighted stable set}

%Mosca [21] has shown that MWS can be solved in time O(n4.5)
In this section, we present a simple algorithm for finding a largest stable set of a \ourgraph graph. We note that Mosca \cite{mosca1999stable} designed an $O(n^{4.5})$-time algorithm to solve the same problem. Our algorithm is faster.  Actually, we will solve a more general problem (defined below) for a more general class. 

\noindent Maximum Weight Stable Set (MWSS)\\
Input: a graph $G$ in which each vertex $v$ is given a weight $w(v)$ that is a positive integer.\\
Output: a stable set $S$ that maximizes $\alpha_w(G) = \sum_{x \in S} w(x) $.

%\marginpar{how does this sentence sound}
We note Brandst\"adt et al. \cite{brandstadt2006p6} proved that the clique-width of a \ourgraph graph is bounded. This also implies a polynomial-time algorithm for MWSS, but this algorithm is based on general techniques for graphs with bounded clique-width and does not use the specific structure of the graphs. Our algorithm is simpler to implement. We also note that it is NP-hard to find a largest stable set of a $K_3$-free graph (\cite{Poljak1974}). 

For a bipartite graph (with weights), the MWSS problem is reducible to  finding a minimum $s$-$t$ cut in a flow network, which is solved via a Maximum Flow algorithm. State of the art algorithms solve this problem in time $O(nm)$ (Orlin \cite{orlin2013max}) or $O(m^{1+o(1)} \log W)$ where $W$ is the maximum weight (Chen et al.\cite{chen2022maximum}).
\begin{Theorem}\label{thm:stableset}
    There is an $O(n^2m+  (nm^{1+o(1)} \log W))$-time algorithm to find a largest weight stable set of a (paw, $P_6$)-free.
\end{Theorem}
\noindent
{\it Proof of Theorem \ref{thm:stableset}}. Let $G$ be a (paw, $P_6$)-free with a given weight function. We may assume without loss of generality that $G$ is connected and co-connected.  If $G$ is complete multipartite, then the theorem trivially holds. So we may assume $G$ is $K_3$-free. Let $M_1$, $M_2$,\dots, $M_m$ be a partition of $V(G)$ into maximal modules. Each set $M_i$ is a stable set (as discussed above). Consider the skeleton $G_s$ of $G$. For each vertex $r_{M_i}$ of $G_s$, assign to it the weight $w_{M_i} = \sum_{x \in M_i} w(x)$. We have $\alpha_w(G_s) = \alpha_w(G)$. Thus,  we only need to solve MWSS for the skeleton $G_s$ of $G$. We will rely on Theorem \ref{thm:char-3-chromatic} and \ref{thm:4-chromatic}. Our algorithm will execute the three steps below.

\noindent Step 1: If $G_s$ is bipartite then we use the maximum flow algorithm(s) and are done. 

\noindent Step 2: Find a bipartite-residual vertex, that is  a vertex $x$ such that $G_s[M(x)]$ is bipartite. This can be done by brute force in $O(n (n+m))$ time. Once we find a bipartite-residual vertex $x$. We can compute $\alpha_w(G_x[M(x)]$. And we know that $\alpha_w(G_s) = max (\alpha(G_s[M(x)])+ w(x), \alpha_w(G-x))$. We can recursively compute $\alpha_w(G-x))$ (that is, repeatedly find a bipartite-residual vertex and remove it from the graph, until there is no bipartite-residual vertex left).  There could be $O(n)$ iterations of this step.  

\noindent Step 3: When there is no more bipartite-residual vertex,  we may assume $G_s$ is isomorphic to a graph in ${\cal F}_1 \cup {\cal F}_2$. We can check this in constant time since the graphs in ${\cal F}_1 \cup {\cal F}_2$ are finite.  We can also solve MWSS in constant time for every graph in ${\cal F}_1 \cup {\cal F}_2$.  \hfill $\Box$

%\begin{Corollary}\label{cor:stable-set}
%  There is a simple polytime algorithm for finding a largest weighted stable set in a $(P_6, paw)$-free graph.  
%\end{Corollary}
%
%\section{$(P_2+P_3)$-free graphs}
%\begin{Theorem}
%    $(P_2+P_3, K_4)$-free graphs are 8-colorable.
%\end{Theorem}
%Known bound, $(P_2+P_3, K_4)$-free graphs may be 5-chromatic. 

%Randerath et al. proved the following theorem.
%\begin{Theorem}[\cite{RANDERATH2002}]\label{thm:Ran2}
%	Let $G$ be a (paw, $P_6$)-free connected graph. Then one of the
%	following statements holds: 
%	\begin{description}
%		\item [(i)] $G$ contains a pair of similar vertices;
%		\item [(ii)]  $G$ is isomorphic to the complete graph $K_n$;
%		\item [(iii)] $G$ is 4-colourable and $G$ contains the Mycielski-Grotzsch graph as induced sub-
%		graph and is an induced subgraph of the Clebsch graph;
%		\item [(iv)] $G$ is 3-colourable and there exists a polynomial algorithm determining a 3-colouring of $G$.
%	\end{description}
%\end{Theorem}

%\section{Conclusions and open problems}\label{sec:con} \marginpar{we may not need this}

% Choose a bibliography style
\bibliographystyle{plain}

% Link your .bib file (omit the .bib extension)
\bibliography{references}
    
\end{document}